%% file: main.tex
\documentclass[11pt,letterpaper]{article}

\usepackage[margin=0.96in]{geometry}
\usepackage[T1]{fontenc}
\usepackage{amsmath,amsthm}
\usepackage{newtxtext}
\usepackage[subscriptcorrection]{newtxmath}
\usepackage{graphicx}
\usepackage{microtype}
\usepackage[authoryear,round]{natbib}
\usepackage[hidelinks]{hyperref}
\hypersetup{
  pdftitle={Semiparametric inference for empirical coefficient functionals with inconsistent high-dimensional nuisance estimates},
  pdfauthor={Shunxing Yan, Weihao Li, and Jun S. Liu}
}

\makeatletter
\AddToHook{env/table/begin}{\let\NR@gettitle\@gobble
  \let\@currentlabelname\@empty
}
\makeatother

\input{notation}
\newlength{\figwidth}

\newtheorem{theorem}{Theorem}
\newtheorem{proposition}{Proposition}
\newtheorem{corollary}{Corollary}
\theoremstyle{remark}
\newtheorem{remark}{Remark}

\title{Semiparametric inference for empirical coefficient functionals with inconsistent high-dimensional nuisance estimates}
\author{SHUNXING YAN\thanks{These authors contributed equally to this work.},
  WEIHAO LI\footnotemark[1], and
  JUN S. LIU\thanks{To whom correspondence should be addressed.}\\[0.5em]
  \small Department of Statistics and Data Science, Tsinghua University\\
  \small Beijing 100084, China\\
  \small \texttt{\{sxyan, liweihao, junsliu\}@tsinghua.edu.cn}}
\date{}

\begin{document}
\maketitle

\begin{abstract}
Optimal estimation and valid inference for low-dimensional functionals under proportional asymptotics, where high-dimensional nuisance parameters cannot be consistently estimated, remain an open problem \citep{maleki2026high}. From a semiparametric perspective, in high-dimensional linear regression without imposing sparsity assumptions on $\beta$, we study estimation and inference for empirical coefficient functionals $F_\varphi(\beta)=p^{-1}\sum_{j=1}^p\varphi(\beta_j)$, which arise widely in applications targeting aggregate effect magnitudes, heterogeneity, or nonlinear summaries. Under a Haar prior on the eigenbasis of the population covariance matrix, we develop a general estimation procedure combining normalized ridge regression, Hermite polynomials, and polynomial approximation. Despite the inconsistency of the ridge estimator, we establish a universal risk bound guaranteeing consistent estimation of $F_\varphi(\beta)$ for every continuous $\varphi$. Matching minimax lower bounds further yield optimal rates for several classes of functionals, including both parametric and other slower rates. For sufficiently regular functionals, we establish asymptotic normality and construct confidence intervals without sample splitting. Finally, we identify a theoretical boundary: even for the second empirical moment when the sample size equals the dimension, the parametric rate $p^{-1}$ is attainable when risk is averaged over the Haar prior, but not uniformly over deterministic covariance matrices with eigenvalues bounded away from zero and infinity; this shows the essential statistical role of averaging over the covariance eigenbasis.
\end{abstract}

\begin{center}
\begin{minipage}{0.9\textwidth}
\end{minipage}
\end{center}

\input{body}

\hypertarget{supplementary-note}{}
\section*{Supplementary Material}
\label{SM}
The Supplementary Material includes proofs, additional minimax rates and examples, spectral formulas for feasible inference, and additional simulation results.

\renewcommand{\bibfont}{\small}
\setlength{\bibsep}{3pt plus 1pt}
\bibliographystyle{plainnat}
\bibliography{paper-ref}
\end{document}

%% file: notation.tex
\DeclareMathOperator{\Prob}{pr}
\DeclareMathOperator{\Var}{var}

\newcommand{\Expect}{E}

%% file: body.tex
\section{Introduction}\label{sec:introduction}

In high-dimensional linear regression, accurate recovery of the regression coefficient vector $\beta = (\beta_1,\ldots,\beta_p)^T\in\mathbb R^p$ can be challenging, especially in the absence of further structural assumptions.
In many applications, interest may lie in aggregate properties of $\beta_1,\ldots,\beta_p$ rather than their individual entries.
Such properties may characterize features of magnitudes and heterogeneity of the coordinates.
For example, genetic association studies often examine the magnitude and distribution of genetic variant effects to characterize the genetic architecture of complex traits \citep[e.g.,][]{zhang2018estimation,o2019extreme}.
Similarly, in physical inverse problems across optics, electromagnetism, and signal processing, one often focuses on global summaries of a spatially or spectrally distributed response, such as aggregate energy, dispersion across modes, or overall phase coherence \citep[e.g.][]{kaipio2005statistical,south2018wavefront,gibiino2022error}.
These motivate the study of empirical moments, absolute moments, and related summaries of the empirical coefficient distribution, which describes how the coordinates $\beta_j$ are distributed across $j = 1,\ldots,p$.
A broad class of such summaries takes the form
\begin{equation}\label{equ:mubiao}
F_\varphi(\beta)
=\frac1p\sum_{j=1}^p\varphi(\beta_j),
\end{equation}
where $\varphi$ is a known function specified according to the scientific question of interest; we refer to quantities of this form as empirical coefficient functionals.
Different choices of $\varphi$ capture distinct features of the empirical coefficient distribution: $\varphi(x) = x^k$ yields the $k$th empirical moment, whereas $\varphi(x) = |x|$ gives the average absolute coefficient.
In scientific applications, trigonometric and exponential choices such as $\varphi(x) = \cos(tx)$ and $\varphi(x) = \exp(tx)$ also arise naturally, capturing average phase coherence, multiplicative effects on the original scale, and the empirical characteristic or moment-generating function.
Other summaries, such as the empirical coefficient variance, which measures the dispersion of the coefficients across coordinates, can be expressed as smooth functions of several such functionals.

The estimation of these functionals can also be viewed from a semiparametric perspective, with a low-dimensional parameter of interest and a high-dimensional nuisance parameter.
Classical semiparametric methods, including those based on influence functions and orthogonal estimating equations, typically require nuisance estimators to converge at sufficiently fast rates  \citep{robinson1988root,bickel1993efficient,chernozhukov2018double}.
Such requirements are difficult to satisfy when $p$ grows proportionally to $n$ and no sparsity assumption is imposed on $\beta$.
In this regime, the coefficient vector generally cannot be consistently estimated, hence standard arguments relying on vanishing nuisance estimation errors may not apply.
Nevertheless, consistent estimation of the low dimensional functional is still possible, by exploiting the structure of the underlying model \citep{jiang2025new}.
For the functionals in \eqref{equ:mubiao}, several additional challenges arise.
For example, nonlinear transformation $\varphi$ can induce nonvanishing plug-in bias even after averaging over coordinates.
Moreover, estimation errors across coordinates are dependent, and their effective variance is unknown.
These complicate both point estimation and the distributional approximation required for uncertainty quantification.
How to estimate $F_\varphi(\beta)$ for general $\varphi$ under these conditions remains an open question \citep{maleki2026high}.
In this work, our goal is to establish optimal estimation rates for broad classes of these functionals and develop feasible inference for sufficiently regular targets.

There has been a substantial literature focusing on certain aggregate quantities for high-dimensional linear regression, including signal strength, explained variance, and other quadratic functionals \citep{dicker2014variance,janson2017eigenprism, guo2019optimal,cai2020semisupervised}.
In the proportional asymptotic regime with $p/n<1$, \citet{guo2022moderate} study inference for quadratic functionals of nonsparse regression coefficients.
More recently, empirical Bayes methods have been proposed to estimate an unknown coefficient distribution and its moments in high-dimensional regression \citep{mukherjee2026mean,fan2026empirical}.
In contrast, we treat $\beta$ as deterministic and target the empirical functionals $F_\varphi(\beta)$ directly, without assuming that the coordinates are drawn from an underlying distribution or that their empirical distribution converges.
Beyond quadratic functionals and moments, we consider broad classes of functions $\varphi$ under both $p<n$ and $p\ge n$ without requiring an isotropic design, characterizing minimax estimation rates and developing feasible inference for sufficiently regular targets.

The empirical coefficient functionals of the form \eqref{equ:mubiao} have been extensively studied in existing literature, especally for the Gaussian sequence model, where an unknown mean vector is observed directly with independent Gaussian noise \citep{10.1214/009053605000000147,10.1214/15-AOS1432}.
For polynomial targets,  Hermite polynomials are standard tools for unbiased estimators of normal means \citep{stefanski1989unbiased}, while \citet{cai2011testing} establish sharp minimax rates for the nonsmooth functional with $\varphi(x)=|x|$.
\citet{collier2019minimax} further studies general additive functionals in sparse Gaussian sequence models, relating their optimal estimation rates to the approximation properties.
These results, however, rely on direct observations with independent coordinatewise noise and do not readily extend to high-dimensional linear regression, which poses a potentially ill-posed inverse problem, especially when $p\ge n$.
Moreover, the random design induces dependence among fitted coordinates, and their effective variance is unknown.
These features introduce additional challenges for both functional estimation and inference.

In this work, we study linear regression in the proportional-dimensional regime, allowing both $p<n$ and $p\ge n$.
The coefficient vector $\beta$ is deterministic with bounded coordinates, and no sparsity assumption is imposed.
Under a Haar prior on the eigenbasis of the population covariance matrix, we begin with normalized ridge regression, which coincides with the ridge specialization of spectrum-aware debiasing \citep{li2026spectrum}.
Benifitting from the Haar prior, the normalized ridge estimator is unbiased, although its coordinatewise estimation errors need not vanish.
We estimate the effective variance of these errors from the data and use Hermite polynomials to correct the bias in nonlinear functionals.
Combining this with polynomial approximation yields an estimator for a broad class of empirical coefficient functionals $F_\varphi(\beta)$.

For estimation, we establish a general risk bound that separates polynomial approximation error and the estimation error of the corresponding polynomial functional.
The analysis accounts for dependence among fitted coordinates and the estimation of the effective variance.
For every fixed continuous $\varphi$, this bound yields consistent estimation of $F_\varphi(\beta)$ with a suitable choice of polynomial degree, even when the preliminary coefficient estimator is inconsistent.
Combined with minimax lower bounds, we establish optimal rates for several classes of functionals.
Every fixed nonconstant polynomial can be estimated at the parametric rate $p^{-1}$, as can nonpolynomial functions with sufficiently rapidly decaying Taylor coefficients, such as $e^{tx}$, $\sin(tx)$, and $\cos(tx)$ for $t\ne0$.
Other functionals have much slower rates: for example, the absolute moment $F_{|x|^s}(\beta)$, with $s>0$ not an even integer, has minimax risk of order $(\log\log p/\log p)^{2s}$.
More generally, the minimax rate is governed by the best uniform polynomial approximation error of $\varphi$; when this error is asymptotically equivalent to $aK^{-s}$ as the degree $K\to\infty$ for constants $a,s>0$, our upper and lower risk bounds also agree in their leading constants.

For statistical inference, we establish asymptotic normality for our estimator of $F_\varphi(\beta)$ for regular $\varphi$ with Taylor coefficients decaying sufficiently rapidly.
The asymptotic variance explicitly accounts for the dependence among fitted coordinates as well as the additional variability induced by estimating the effective variance.
We further construct a consistent estimator of this variance, yielding feasible confidence intervals with uniformly valid asymptotic coverage without sample splitting.
Moreover, we derive a joint Gaussian approximation for any fixed collection of polynomial functionals, enabling inference via the delta method for smooth functions of these targets, such as the empirical variance of $\beta_1,\ldots,\beta_p$.

Finally, we examine  statistical roles of the random covariance eigenbasis.
Because our estimation and inference guarantees average over the Haar prior, a natural question is whether this averaging is necessary.
To this end, we consider unknown deterministic $\Sigma$ and $\beta$ satisfying $I_p/2 \preceq \Sigma \preceq I_p$ and $\|\beta\|_\infty \leq B$.
For $m_2 = \|\beta\|_2^2/p$ with $n = p$, we establish a minimax lower bound showing that no estimator achieves a uniform parametric rate $p^{-1}$, even when the noise variance is known.
In contrast, the parametric rate is attainable when the risk is averaged over the Haar prior.
Together, these results delineate an important boundary: the parametric rate $p^{-1}$ is attainable when risk is averaged over the Haar prior, but not uniformly over deterministic well-conditioned covariance matrices; which shows the essential statistical role of averaging over the covariance eigenbasis.

\medskip

\noindent\textit{Notation.}
For a vector $x$, we write $\|x\|_\infty=\max_j|x_j|$ for its maximum norm; for a function $f$ on $[-B,B]$, $\|f\|_\infty=\sup_{|x|\le B}|f(x)|$ denotes the uniform norm.
For symmetric matrices, $A_1\preceq A_2$ means that $A_2-A_1$ is positive semidefinite.
We write $t_+=[t]_+=\max\{t,0\}$ and use $\deg P$ for the degree of a polynomial $P$.
For nonnegative sequences $a_p$ and positive sequences $b_p$, $a_p\lesssim b_p$ means that $a_p\le Cb_p$ for all sufficiently large $p$; $a_p\asymp b_p$, equivalently $a_p=\Theta(b_p)$, means that both $a_p\lesssim b_p$ and $b_p\lesssim a_p$ hold.
Unless stated otherwise, $c,C$ denote positive constants that independent of $n,p$.
\section{Model and estimation procedure}
\label{sec:model-estimation}

\subsection{Model and target}
\label{subsec:model}

Consider the standard linear regression model
\begin{equation}
Y=X\beta+\varepsilon,
\label{eq:model}
\end{equation}
where $Y\in\mathbb R^n$, $X\in\mathbb R^{n\times p}$, and $\beta\in\mathbb R^p$ is a deterministic unknown coefficient vector.
The errors satisfy $\varepsilon\sim N(0,\sigma^2I_n)$ with bounded variance $\sigma^2$, and are independent of $X$.
Conditional on a population covariance matrix $\Sigma$, the rows of $X$ are independent $N(0,\Sigma/n)$ vectors.
Specifically, we assume that the population covariance satisfies $cI_p\preceq\Sigma\preceq CI_p$ for some $0<c<C<\infty$.
The coefficient vector satisfies $\|\beta\|_\infty\le B$ for some fixed constant $B>0$.
In this work, we consider the proportional-dimensional regime $n,p\to\infty$, with $p/n$ bounded above and away from zero.
No sparsity assumption is imposed on $\beta$.
Here, the $n^{-1}$ scaling keeps the signal variance of each observation bounded even without sparsity, since $\Var(X_{i\cdot}\beta\mid\Sigma) =\beta^\top\Sigma\beta/n\le CpB^2/n=O(1)$.

By the spectral decomposition, we have
\begin{equation}
\Sigma=U\Lambda U^\top,
\label{eq:covariance}
\end{equation}
where $\Lambda$ is a diagonal matrix of population eigenvalues and $U \in \mathbb O_p$ is the orthogonal matrix of eigenvectors.
In the following, we
model this unknown orientation as uniformly random a priori, taking $U$ to follow the Haar distribution \citep{li2026spectrum}, i.e. the uniform distribution on the orthogonal group $\mathbb O_p$.
A single realization of $U$ is shared by all $n$ observations.

For a given continuous function $\varphi:[-B,B]\to\mathbb R$, the empirical coefficient functional of interest is
\begin{equation}
F_\varphi(\beta)
=\frac1p\sum_{j=1}^p\varphi(\beta_j).
\label{eq:functional}
\end{equation}
These functionals summarize aggregate regression effects without requiring recovery of individual coefficients.
For example, the empirical coefficient moments $m_k=p^{-1}\sum_{j=1}^p\beta_j^k$ include the first moment $m_1$ (the mean of the coefficients), the second moment $m_2$ (the average squared magnitude), and the fourth moment $m_4$, which places greater weight on large coefficients.
Furthermore, the empirical coefficient variance,
\[
m_2-m_1^2
=\frac1p\sum_{j=1}^p(\beta_j-m_1)^2,
\]
measures dispersion across coordinates.
Another example is the average absolute coefficient, which satisfies
\[
F_{|\cdot|}(\beta) =\frac1p\sum_{j=1}^p |\beta_j|
=\frac1p\max_{\|a\|_\infty\le1}a^\top\beta,
\]
representing the maximum normalized linear effect over coordinatewise bounded covariate changes.

\subsection{Normalized ridge and variance estimation}
\label{subsec:ridge}

For a fixed $\lambda>0$, consider the ridge estimator
\[
\widehat\beta_\lambda
=(X^\top X+\lambda I_p)^{-1}X^\top Y.
\]
Let $s_1,\ldots,s_p \geq 0$ denote the nonnegative eigenvalues of $X^\top X$ (the sample spectrum).
Along the corresponding sample eigendirections, ridge regression shrinks the coefficients by $s_j/(s_j+\lambda)$.

Recalling that $U$ is Haar-distributed, conditional on the sample spectrum, the sample eigendirections are also rotationally invariant; that is, the eigenvector matrix of $X^\top X$ can be taken to be Haar-distributed on $\mathbb O_p$.
Therefore
\[
\Expect\left\{
(X^\top X+\lambda I_p)^{-1}X^\top X
\mid s_1,\ldots,s_p
\right\}
=a_\lambda I_p,
\qquad
a_\lambda=\frac1p\sum_{j=1}^p
\frac{s_j}{s_j+\lambda}.
\]
This means, although $\Expect(\widehat\beta_\lambda\mid X) =(X^\top X+\lambda I_p)^{-1}X^\top X\beta$ generally exhibits direction-dependent shrinkage, averaging over the sample eigendirections yields $\Expect(\widehat\beta_\lambda\mid s_1,\ldots,s_p) =a_\lambda\beta.$
This motivates the normalized ridge estimator
\begin{equation}
\widetilde\beta
=\frac{\widehat\beta_\lambda}{a_\lambda},
\label{eq:normalized_ridge}
\end{equation}
which is unbiased for $\beta$.
This estimator coincides with the ridge specialization of spectrum-aware debiasing proposed by \citet{li2026spectrum}, which develop a general debiasing framework for regularized estimators under right-rotationally invariant designs.
Here, we use the normalized ridge estimator as a preliminary estimator for nonlinear functionals of the coefficient vector.

Although the normalization removes the average ridge shrinkage and yields an unbiased estimator, the estimation error need not diminish.
We quantify this error by the effective variance
\begin{equation}
v=\frac1p\Expect\left(
\|\widetilde\beta-\beta\|^2
\mid s_1,\ldots,s_p
\right).
\label{eq:effective_variance}
\end{equation}
The effective variance $v$ accounts for variation in the sample eigendirections and observation noise, and need not vanish as $n\rightarrow\infty$ in the proportional-dimensional regime.

To estimate $v$, we first estimate the second moment $m_2=\|\beta\|^2/p$.
Note that $Y^\top X\widetilde\beta/p$ and $\|Y\|^2/n$ have the same noise contribution in their conditional expectations, we have
\[
\begin{aligned}
&\Expect\left(
\frac{Y^\top X\widetilde\beta}{p}
-\frac{\|Y\|^2}{n}
\Biggm| s_1,\ldots,s_p
\right)=
\left\{
\frac{\operatorname{tr}(X^\top X)}{pa_\lambda}
-\lambda
-\frac{\operatorname{tr}(X^\top X)}{n}
\right\}m_2.
\end{aligned}
\]
We therefore define an estimator:
\begin{equation}
\widehat m_2
=\frac{
Y^\top X\widetilde\beta/p-\|Y\|_2^2/n
}{
\operatorname{tr}(X^\top X)/(pa_\lambda)
-\lambda-\operatorname{tr}(X^\top X)/n
},
\label{eq:second_moment_estimator}
\end{equation}
The denominator is almost surely positive for $n\ge2$.
The estimator is related to the moment-based estimators of quadratic signal strength in \citet{dicker2014variance} and \citet{janson2017eigenprism}, with the spectral weights here determined by the normalized ridge estimator.

Furthermore, the conditional unbiasedness of $\widetilde\beta$ implies $ \Expect\left( {\|\widetilde\beta\|^2}/{p} \Bigm| s_1,\ldots,s_p \right)=m_2+v. $
We therefore estimate $v$ by
\begin{equation}
\widehat v ={\|\widetilde\beta\|_2^2}/p
-\widehat m_2.
\label{eq:variance_estimator}
\end{equation}

\subsection{Estimation for nonlinear functionals}
\label{subsec:functional_estimator}

Although $\widetilde\beta$ is unbiased, direct plug-in estimation of nonlinear functionals generally incurs nonvanishing bias.
To illustrate, consider the Gaussian location model $W = b + \sqrt{v}G$, where $G \sim N(0,1)$ and $v \geq 0$.
Then $\Expect(W^2) = b^2 + v$ and $\Expect(W^4) = b^4 + 6vb^2 + 3v^2$, so the plug-in estimators $W^2$ and $W^4$ are biased for $b^2$ and $b^4$, respectively.
This bias is an intrinsic consequence of nonlinearity and does not diminish upon aggregation over coordinates.
This motivates us to use Hermite polynomials:
\begin{equation}
H_k(x;v)
=k!\sum_{r=0}^{\lfloor k/2\rfloor}
\frac{(-v/2)^r x^{k-2r}}
{r!(k-2r)!},
\qquad k\ge0,
\label{eq:Hermite}
\end{equation}
which satisfy
\[
\Expect(H_k(b+\sqrt{v}G;v))=b^k, \quad \text{for } G\sim N(0,1).
\]
They are standard tools for estimation of functions of a Gaussian mean \citep{stefanski1989unbiased,cai2011testing}.
Two commonly used cases are $H_2(x;v) = x^2 - v$, $H_4(x;v) = x^4 - 6v x^2 + 3v^2$.

For a general continuous function $\varphi$, we let
\[
P_K(x)=\sum_{k=0}^K a_kx^k
\]
be a polynomial of degree at most $K\le\lfloor\sqrt p\rfloor$ that approximates $\varphi$ uniformly on $[-B,B]$.
Applying the corresponding Hermite corrections to the normalized ridge estimator $\widetilde\beta$, with the effective variance replaced by $\widehat v$, we define the Hermite-based functional estimator
\begin{equation}
\widehat F_\varphi
=\frac1p\sum_{j=1}^p
\sum_{k=0}^K
a_kH_k(\widetilde\beta_j;\widehat v).
\label{eq:functional_estimator}
\end{equation}
Specifically, for $\varphi(x) = x^2$, taking $P_K(x) = x^2$ recovers the estimator $\widehat{F}_{x^2} = \|\widetilde\beta\|^2/p - \widehat{v} = \widehat{m}_2$ in view of \eqref{eq:variance_estimator}.
In general, when $\varphi$ is a polynomial, we set $P_K = \varphi$, which eliminates the approximation error entirely.
For continuous nonpolynomial functions $\varphi$, $K$ may increase with $p$ to balance the approximation error against the estimation error for the polynomial functional $F_{P_K}(\beta)$.
To control the variance of high-order Hermite corrections, all degree choices considered below satisfy $K \leq \lfloor\sqrt{p}\rfloor$ for all sufficiently large $p$.
The resulting minimax convergence rates and the associated choices of $P_K$ are developed in Section~\ref{sec:optimal-estimation}.

The same $\widetilde\beta$ and $\widehat v$ can be used to estimate different functionals $F_\varphi$, with only the polynomial approximation coefficients varying.
However, extending the Hermite correction from the Gaussian reference model to proportional-dimensional regression presents substantial theoretical challenges.
The coordinates of $\widetilde\beta$ are dependent through the random design, while the effective variance $v$ is estimated from the same observations.
Both effects can contribute to the leading-order fluctuations of the functional estimators and cannot be treated as negligible.
Controlling their joint impact is a central challenge in establishing the risk bounds and asymptotic inference developed below.
\section{Optimal functional estimation}
\label{sec:optimal-estimation}

\subsection{General risk bounds}
\label{subsec:risk-bounds}
To evaluate the accuracy for an estimator $\widehat F_\varphi$ of the functional $F_\varphi(\beta)$, we consider the maximal mean squared error $\sup_{\theta\in\Theta_p}\Expect\{(\widehat F_\varphi-F_\varphi(\beta))^2\}$, where the supremum is over
\[
\Theta_p
=
\left\{(\Lambda,\beta,\sigma^2):
\Lambda\text{ is diagonal}, c_\Lambda I_p\preceq\Lambda\preceq C_\Lambda I_p,
\beta\in[-B,B]^p, 0\le \sigma^2\le C_\sigma
\right\},
\]
with some universal constants $c_\Lambda,C_\Lambda, C_\sigma > 0$.
The expectation is taken over the random orientation $U$, the Gaussian design and the observation noise.
In the following, the ridge parameter $\lambda>0$ is fixed.

We first establish a risk bound for the estimator in \eqref{eq:functional_estimator} by decomposing its error into the estimation error for the polynomial functional and the approximation error:
\begin{equation}
\widehat F_\varphi-F_\varphi(\beta)
=\{\widehat F_\varphi-F_{P_K}(\beta)\}
+F_{P_K-\varphi}(\beta).
\label{eq:functional-error-decomposition}
\end{equation}
Since $|F_{P_K-\varphi}(\beta)| \le\|\varphi-P_K\|_\infty$, this decomposition allows us to balance the approximation error against the estimation error through the choice of $K$.

\begin{theorem}[Risk upper bound]
\label{thm:functional-risk}
There exists a constant $A\ge1$, depending only on the fixed model bounds and $\lambda$, such that, for all sufficiently large $n,p$ in the proportional regime, the estimator in \eqref{eq:functional_estimator} constructed from any deterministic polynomial $P_K(x)=\sum_{k=0}^K a_kx^k$ with $K\le\lfloor\sqrt p\rfloor$ satisfies
\begin{equation}
\sup_{\theta\in\Theta_p}
\Expect\{(\widehat F_\varphi-F_\varphi(\beta))^2\}
\le
\left\{
\|\varphi-P_K\|_\infty
+
\frac1{\sqrt p}
\sum_{k=1}^K |a_k|(A\sqrt{k})^k
\right\}^2.
\label{eq:functional-risk-bound}
\end{equation}
The constant does not depend on $K$, the polynomial coefficients or $\varphi$.
\end{theorem}

A direct consequence of Theorem~\ref{thm:functional-risk} is the consistency of $\widehat F_\varphi$ for every continuous function $\varphi$ on $[-B,B]$.
Because any such $\varphi$ can be approximated uniformly by polynomials and the estimation error in \eqref{eq:functional-risk-bound} vanishes as $p\to\infty$ for each fixed polynomial, letting $K$ grow sufficiently slowly yields uniform consistency.
This holds even though $\widetilde\beta$ is generally inconsistent for $\beta$ and direct plug-in estimators such as $p^{-1}\sum_{j=1}^p\widetilde\beta_j^2$ incur conditional bias $v$ for $m_2$; the Hermite correction eliminates this bias without requiring consistent recovery of individual coordinates.

The bound in \eqref{eq:functional-risk-bound} separates the polynomial approximation error $\|\varphi-P_K\|_\infty$ from the estimation error $p^{-1/2}\sum_{k=1}^K|a_k|(A\sqrt{k})^k$.
The factor $p^{-1/2}$ reflects the averaging over $p$ coordinates, while $(A\sqrt{k})^k$ captures the rapidly increasing variability of higher-order Hermite corrections.
Indeed, the errors of $\widetilde\beta$ do not vanish, and their Gaussian-type moments of order $2k$ can grow as $(ck)^k$, yielding an $L^2$ scale of $(A\sqrt{k})^k$ for the higher-order corrections.
Our risk bound controls these fluctuations despite the dependence among fitted coordinates and the estimation of $v$ from the same data.
The coefficients $a_k$ further determine how much each moment contributes to the estimation error.
Thus, the choice of $P_K$ must balance approximation accuracy against the statistical cost of its polynomial terms.
For a fixed polynomial, taking $P_K=\varphi$ eliminates the approximation error and yields a squared-error risk of order $p^{-1}$.
For general continuous targets, Section~\ref{subsec:optimal-rates} illustrates how the trade-off between approximation and estimation errors guides the choice of $P_K$ and shapes the resulting minimax rates.

The proof relies on a Gaussian coupling conditional on the sample spectrum.
On a high-probability spectral event, we construct a Gaussian vector $W$ with independent coordinates and conditional distribution $N(\beta,vI_p)$, such that $W$ approximates $\widetilde\beta$ well enough in suitable moment sense.
The Hermite identity, together with bounds on the coupling error and $\widehat v-v$, then gives $\bigl\{\Expect\bigl[\bigl(p^{-1}\sum_{j=1}^p H_k(\widetilde\beta_j;\widehat v)-m_k\bigr)^2\bigr]\bigr\}^{1/2}\lesssim p^{-1/2}(A\sqrt{k})^k$, which quantifies the estimation error of the $k$-th empirical moment and its dependence on the moment order $k$.
Combining these moment bounds with the polynomial coefficients and the uniform approximation error yields \eqref{eq:functional-risk-bound}.

We next establish lower bounds for the considered estimation problem.

\begin{theorem}[Minimax lower bound]
\label{thm:functional-lower-bound}
For every fixed continuous function $\varphi$ that is nonconstant on $[-B,B]$, there exist a constant $C_\varphi>0$, integers $K_p=(1+o(1))\log p/\log\log p$, and numbers $\epsilon_p\to0$ such that, for all sufficiently large $n,p$ in the proportional regime,
\begin{equation}
\begin{split}
&\inf_T\sup_{\theta\in\Theta_p}
\Expect\{(T(X,Y)-F_\varphi(\beta))^2\} \ge
\frac{1}{C_\varphi p}
+
\left[
(1-\epsilon_p)
\inf_{\deg P\le K_p}\|\varphi-P\|_\infty
-\frac{C_\varphi}{\sqrt p}
\right]_+^2,
\end{split}
\label{eq:minimax-lower-bound}
\end{equation}
where $[x]_+=\max\{x,0\}$ and the infimum is over all measurable estimators based on $(X,Y)$.
\end{theorem}

Theorem~\ref{thm:functional-lower-bound} identifies two fundamental limitations of functional estimation.
The first term in \eqref{eq:minimax-lower-bound} yields the parametric lower bound, while the second captures how the regularity of $\varphi$ limits the estimation accuracy.
Here, the regularity of $\varphi$ is characterized by the best polynomial approximation error.
To establish this, we construct two auxiliary distributions whose moments agree up to degree $K_p$, but whose expectations of $\varphi$ differ by an amount comparable to this approximation error.
The corresponding observation distributions are asymptotically indistinguishable, despite this difference in the target functional.
Since the lower bound applies to all estimators based on the full observations $(X,Y)$, the difficulty associated with polynomial approximation is intrinsic to the problem rather than a limitation of our estimation procedure.
Combined with Theorem~\ref{thm:functional-risk}, this establishes matching minimax rates for the function classes considered below.

\subsection{Optimal rates and examples}
\label{subsec:optimal-rates}
Theorems~\ref{thm:functional-risk} and~\ref{thm:functional-lower-bound} show that empirical coefficient moments can be estimated at the parametric rate.
For example, the second and fourth empirical moments are estimated by $\widehat m_2 = \widehat F_{x^2} = p^{-1}\sum_{j=1}^p H_2(\widetilde\beta_j;\widehat v)$ and $\widehat m_4 = \widehat F_{x^4} = p^{-1}\sum_{j=1}^p H_4(\widetilde\beta_j;\widehat v)$.
For $\varphi(x)=x^k$ with fixed $k\ge1$, taking $P_K=\varphi$ eliminates the approximation error and yields minimax mean squared error of order $p^{-1}$.
Previously, parametric-rate estimation of quadratic signal strength was established under isotropic Gaussian designs by \citet{dicker2014variance} and \citet{janson2017eigenprism}, whereas for $p/n\to\kappa\in(0,1)$, \citet{guo2022moderate} obtained rate-optimal estimation of the squared coefficient norm under general Gaussian designs.
In our setting, the parametric rate holds for every fixed moment order under both $p<n$ and $p\ge n$, and extends beyond polynomial targets: the following theorem shows that it is attained whenever the Taylor coefficients of $\varphi$ decay sufficiently rapidly.

\begin{theorem}[Parametric minimax rates]
\label{thm:parametric-rates}
Let $\varphi$ be fixed and nonconstant on $[-B,B]$.
Suppose that $\varphi$ admits a Taylor expansion $ \varphi(x)=\sum_{k=0}^{\infty}a_kx^k $ for $|x|\le B,$ with
\begin{equation}
\sum_{k=1}^{\infty}|a_k|(A\sqrt{k})^k<\infty,
\label{eq:power-series-condition}
\end{equation}
where $A$ is as in Theorem~\ref{thm:functional-risk}.
Let $P_K(x)=\sum_{k=0}^K a_kx^k$ be its degree-$K$ Taylor polynomial, with $K=\lfloor 2\log p/\log\log p\rfloor$.
Then the estimator in \eqref{eq:functional_estimator} attains the minimax rate
\begin{equation}
\label{eq:parametric-risk}
\sup_{\theta\in\Theta_p}
\Expect\{(\widehat F_\varphi-F_\varphi(\beta))^2\}
\asymp
\inf_T\sup_{\theta\in\Theta_p}
\Expect\{(T(X,Y)-F_\varphi(\beta))^2\}
\asymp p^{-1}.
\end{equation}
\end{theorem}

The condition $\sum_{k=1}^{\infty}|a_k|(A\sqrt{k})^k < \infty$ imposes a  regularity requirement strictly stronger than analyticity on a neighbourhood  of $[-B,B]$: the Taylor coefficients must decay rapidly enough to offset the increasing cost $(A\sqrt{k})^k$ of estimating higher-order moments.
For fixed $t\ne0$, this condition holds for $\exp\{tx\}$, $\cos(tx)$ and $\sin(tx)$.
However, analyticity alone does not guarantee the parametric rate.
For example, when $\varphi(x)=\exp\{tx^3\}$ with fixed $t>0$, the best uniform polynomial approximation error is $\exp\{-(1/3+o(1))K\log K\}$, yielding a minimax mean squared error of $p^{-2/3+o(1)}$ by Proposition~\ref{prop:analytic-rates}(ii) in the Supplementary Material, compared with order $p^{-1}$ for $\exp\{tx\}$.
Thus, even among entire functions, the parametric rate is not guaranteed.

We turn next to targets whose best uniform polynomial approximation error decays algebraically.
This regime arises naturally for nonsmooth functionals, a canonical example being the average absolute coefficient $F_{|x|}(\beta) = p^{-1}\sum_{j=1}^p |\beta_j|$, for which the best approximation error of $|\cdot|$ decays at rate $K^{-1}$.
The following theorem establishes the minimax rates in this setting.

\begin{theorem}[Minimax rates under algebraic approximation]
\label{thm:algebraic-rates}
Let $\varphi$ be fixed and continuous on $[-B,B]$, and let $P_K$ be its best uniform approximating polynomial of degree at most $K$.
Suppose that $\|\varphi-P_K\|_\infty\asymp K^{-s}$ for some $s>0$.
Using $P_K$ with $K=\lfloor\log p/\log\log p\rfloor$ in \eqref{eq:functional_estimator}, the resulting estimator attains the minimax rate
\begin{equation}
\label{eq:algebraic-approximation-rate}
\sup_{\theta\in\Theta_p}
\Expect\{(\widehat F_\varphi-F_\varphi(\beta))^2\} \asymp
\inf_T\sup_{\theta\in\Theta_p}
\Expect\{(T(X,Y)-F_\varphi(\beta))^2\}
\asymp
\left(\frac{\log\log p}{\log p}\right)^{2s}.
\end{equation}
If, in addition, $K^s\|\varphi-P_K\|_\infty\to a$ for some $a>0$, then the risk upper bound and the minimax lower bound underlying \eqref{eq:algebraic-approximation-rate} are both asymptotically equivalent to $a^2(\log\log p/\log p)^{2s}$.
In particular, the ratio of these bounds converges to one.
\end{theorem}

Consider the absolute-moment functional
\[
F_{|x|^r}(\beta) = \frac{1}{p}\sum_{j=1}^p |\beta_j|^r,
\]
where $r>0$ is not an even integer, the approximation constant is explicit in terms of the Bernstein constant, defined by $ \mathfrak B_r = \lim_{K\to\infty} K^r\inf_{\deg P\le K} \sup_{|x|\le1}\bigl||x|^r-P(x)\bigr| \in(0,\infty) $ \citep{lubinsky2007bernstein}.
Rescaling the approximation result to $[-B,B]$, Theorem~\ref{thm:algebraic-rates} establishes sharp optimality: the upper bound for $\sup_{\theta\in\Theta_p} \Expect\{(\widehat F_{|x|^r}-F_{|x|^r}(\beta))^2\}$ and the lower bound for $\inf_T\sup_{\theta\in\Theta_p} \Expect\{(T(X,Y)-F_{|x|^r}(\beta))^2\}$ are both of the form
\begin{equation}
\begin{aligned}
(1+o(1))\mathfrak B_r^2B^{2r}
\left(\frac{\log\log p}{\log p}\right)^{2r},
\end{aligned}
\label{eq:absolute-moment-rate}
\end{equation}
This rate is the same as in Gaussian sequence model \citep{cai2011testing,collier2019minimax}.
In particular, the average absolute coefficient $F_{|x|}(\beta)$, has minimax risk of order $(\log\log p/\log p)^2$.
The positive-part functional $p^{-1}\sum_{j=1}^p(\beta_j)_+$ has a similar interpretation as $p^{-1}\max_{a\in[0,1]^p}a^\top\beta$.
Since $x_+=(x+|x|)/2$, for every $K\ge1$, $ \inf_{\deg P\le K}\|(\cdot)_+-P\|_\infty = \frac12 \inf_{\deg P\le K}\||\cdot|-P\|_\infty. $
Its minimax risk consequently has order $(\log\log p/\log p)^2$, with leading constant $\mathfrak B_1^2B^2/4$.

H\"older smoothness provides a familiar sufficient condition for the approximation bound in Theorem \ref{thm:algebraic-rates}.
Recall that a function $\varphi$ belongs to the H\"older class $C^{m,\nu}([-B,B])$, where $m\ge0$ is an integer and $0<\nu\le1$, if $\varphi\in C^m([-B,B])$ and
\[
|\varphi^{(m)}(x)-\varphi^{(m)}(y)|
\le L|x-y|^\nu,
\qquad x,y\in[-B,B],
\]
for some constant $L>0$.
Jackson's approximation theorem gives $\|\varphi-P_K\|_\infty\le C_\varphi K^{-(m+\nu)}$ \citep{gine2021mathematical}.
Theorem~\ref{thm:functional-risk}, with $K=\lfloor\log p/\log\log p\rfloor$, then gives
\[
\sup_{\theta\in\Theta_p}
\Expect\left[
\{\widehat F_\varphi-F_\varphi(\beta)\}^2
\right]
\le
C_\varphi
\left(\frac{\log\log p}{\log p}\right)^{2(m+\nu)}.
\]

Theorem~\ref{thm:algebraic-rates} establishes minimax rates for functionals with polynomial decaying approximation errors.
Faster approximation can lead to substantially faster estimation.
For example, $\varphi(x)=(b-x)^{-1}$ with fixed $b>B$ has geometrically decaying approximation error, yielding a minimax risk of order $\exp\{-\Theta(\log p/\log\log p)\}$, which is faster than any fixed negative power of $\log p$ but slower than any fixed negative power of $p$.
For more minimax results, with geometric and faster polynomial approximation, see Section~\ref{sec:supp-faster-rates} of the Supplementary Material.

\section{Feasible inference}
\label{sec:inference}

The previous section established minimax estimation rates for empirical coefficient functionals, including the parametric rate for sufficiently regular targets and slower rates for others.
We now turn to statistical inference for functionals attaining the parametric rate.
Although the Gaussian coupling used to derive the risk bounds approximates $\widetilde\beta$ by a vector with independent Gaussian coordinates, this approximation alone does not characterize the fluctuations of $\widehat F_\varphi$ at the $p^{-1/2}$ scale.
At this scale, dependence among the fitted coordinates and estimation of the effective variance $v$ from the same observations can both contribute to the asymptotic variance.
We account for these effects in \eqref{eq:cltvariance} and establish the asymptotic normality.

Throughout this section, we retain the basic model setting in Section~\ref{subsec:model}, fix $\lambda>0$, and
assume $\sigma^2\ge c_\sigma$ with fixed $c_\sigma > 0$. In other words,
in this section we restrict the parameter space to
\begin{equation}
\Theta_p^+=\{\theta\in\Theta_p:\sigma^2\ge c_\sigma\}
\label{eq:positive-noise}
\end{equation}
to ensure that the asymptotic variance is bounded away from zero, thereby avoiding degeneracy.

\begin{theorem}[Gaussian approximation]
\label{thm:functional-clt}
Let $\varphi$ be a fixed nonconstant function admitting a Taylor expansion $\varphi(x)=\sum_{k=0}^\infty a_kx^k$ for $|x|\le B$, with coefficients satisfying
\begin{equation}
\sum_{k=1}^\infty |a_k|(A\sqrt{k})^k<\infty,
\label{eq:inference-coefficient-condition}
\end{equation}
where $A$ is a sufficiently large constant depending only on the fixed model bounds and $\lambda$.
Using the degree-$K$ Taylor polynomial with $K=\lfloor2\log p/\log\log p\rfloor$ in \eqref{eq:functional_estimator}, then
\begin{equation}
\sup_{\theta\in\Theta_p^+}
\sup_{z\in\mathbb R}
\left|
\Prob\left\{
\frac{\sqrt p\{\widehat F_\varphi-F_\varphi(\beta)\}}
{\tau_\varphi}\le z
\right\}-\Phi(z)
\right|
\to 0,
\label{eq:unconditional-clt}
\end{equation}
where $\Phi$ denotes the standard normal distribution function, and the
asymptotic variance
\begin{equation}
\begin{split}
\tau_\varphi^2=&
\sum_{\ell=1}^\infty
\frac{v^\ell}{\ell!}F_{(\varphi^{(\ell)})^2}
+d\{F_{x\varphi'}-m_2F_{\varphi''}\}^2+c_{12}F_{\varphi''}\{F_{x\varphi'}-m_2F_{\varphi''}\}\\
& +\frac14c_{22}F_{\varphi''}^2-2vF_{x\varphi'}F_{\varphi''}
+\left(m_2v-{v^2}/{2}\right)F_{\varphi''}^2,
\end{split}
\label{eq:cltvariance}
\end{equation}
is bounded above and away from zero with high probability.
For nonpolynomial $\varphi$, \eqref{eq:cltvariance} defines $\tau_\varphi^2$ on the spectral event $\mathcal E$ in \eqref{eq:proof1-goodevent} of the Supplementary Material; set $\tau_\varphi^2=1$ on $\mathcal E^c$.
For polynomial $\varphi$, use \eqref{eq:cltvariance} on the full sample space.
Here, $d=\frac1{pa_\lambda^2}\sum_{j=1}^p \left(\frac{s_j}{s_j+\lambda}\right)^2-1$, $c_{12}$ is a cross-covariance coefficient, and $c_{22}$ is the asymptotic variance of $\sqrt p(\widehat m_2-m_2)$; their explicit definitions and spectral formulas are given in \eqref{eq:inference-spectral-terms} of the Supplementary Material.
\end{theorem}

On high probability event $\mathcal E$, the series in \eqref{eq:cltvariance} is absolutely convergent under \eqref{eq:inference-coefficient-condition}; for polynomial $\varphi$, the sum is finite for every sample spectrum.
The first term corresponds to the variance of the estimator on the $\sqrt p$ scale in the reference model with independent Gaussian observations $N(\beta_j,v)$ and known $v$.
The remaining terms account for dependence among the fitted coordinates and estimation of $v$ from the same data.

For the empirical mean $m_1$, setting $\varphi(x)=x$ in \eqref{eq:cltvariance} gives $\tau_x^2=v+dm_1^2$.
Compared with the independent Gaussian reference model, the term $dm_1^2$ captures the additional variation arising from dependence among the fitted coordinates.
For the second moment, the identity $\widehat F_{x^2}=\widehat m_2$ from \eqref{eq:variance_estimator} yields $\tau_{x^2}^2=c_{22}$.
In this case, the independent Gaussian variance $4vm_2+2v^2$ is exactly canceled by the additional terms in \eqref{eq:cltvariance}, reflecting the use of the same data to estimate $v$.

Theorem~\ref{thm:functional-clt} applies to nonconstant polynomial and sufficiently regular nonpolynomial functions $\varphi$, including $e^{tx}$, $\sin(tx)$, and $\cos(tx)$ for $t\ne0$.
It allows zero signal and does not require convergence of the empirical coefficient or population spectral distributions.
For statistical inference from data, we need to estimate $\tau_\varphi^2$, which depends on unknown coefficient functionals, $m_2$, $v$, and $\sigma^2$.
All these quantities can be estimated from the same observations.
In particular, we define
\begin{equation}
\widehat{\sigma^2}
=\max\left\{
\frac{\|Y\|_2^2}{n}
-\frac{\operatorname{tr}(X^\top X)}{n}\widehat m_2,0
\right\}.
\label{eq:noisehat}
\end{equation}
To estimate $\tau_\varphi^2$, replace $m_2$ and $v$ in \eqref{eq:cltvariance} by $\widehat m_2$ and $\widehat v$, and replace $F_{(\varphi^{(\ell)})^2}$, $F_{x\varphi'}$, and $F_{\varphi''}$ by their corresponding estimators.
Evaluate $c_{12}$ and $c_{22}$ by substituting $\widehat m_2$ and $\widehat{\sigma^2}$ for $m_2$ and $\sigma^2$ in \eqref{eq:inference-spectral-terms}.
The spectral weights in \eqref{eq:inference-weights} and the coefficient $d$ are computed from $X$.
For a nonpolynomial $\varphi$, we apply this procedure to its Taylor polynomial with degree $\lfloor\sqrt{\log p}\rfloor$.
Denote the resulting plug-in variance estimator by $\widetilde{\tau_\varphi^2}$.
Since it may be nonpositive in finite samples, define the truncated variance estimator
\begin{equation}
\widehat\tau_\varphi^2
=\max\{\widetilde{\tau_\varphi^2},2/(n+p)\},
\label{eq:truncated-variance}
\end{equation}
and let $\widehat\tau_\varphi$ be its positive square root, which provides a positive denominator in the studentized statistic.

\begin{proposition}
\label{prop:variance-consistency}
Under the conditions of Theorem~\ref{thm:functional-clt},
\begin{equation}
\widehat\tau_\varphi^2-\tau_\varphi^2=o_{\Prob}(1)
\label{eq:conditionalvarcons}
\end{equation}
uniformly over $\theta\in\Theta_p^+$.
\end{proposition}

The proof also shows consistency of the untruncated variance estimate $\widetilde{\tau_\varphi^2}$.
Since $\tau_\varphi^2$ is bounded away from zero with high probability, the lower threshold $2/(n+p)$ is inactive with probability tending to one.
Studentizing with $\widehat\tau_\varphi$ gives the following conclusion.

\begin{corollary}
\label{cor:feasible-clt}
Under the conditions of Theorem~\ref{thm:functional-clt},
\begin{equation}
\sup_{\theta\in\Theta_p^+}
\sup_{z\in\mathbb R}
\left|
\Prob\left\{
\frac{\sqrt p\{\widehat F_\varphi-F_\varphi(\beta)\}}
{\widehat\tau_\varphi}\le z
\right\}-\Phi(z)
\right|\to 0.
\label{eq:studentized-clt}
\end{equation}
\end{corollary}

This result establishes the asymptotic normality for the studentized statistics.
Specifically, we can obtain the confidence interval
\begin{equation}
\left[
\widehat F_\varphi-z_{1-\alpha/2}\frac{\widehat\tau_\varphi}{\sqrt p},
\widehat F_\varphi+z_{1-\alpha/2}\frac{\widehat\tau_\varphi}{\sqrt p}
\right],
\label{eq:functional-confidence-interval}
\end{equation}
where $z_{1-\alpha/2}=\Phi^{-1}(1-\alpha/2)$.
For any fixed $\alpha\in (0,1)$, its coverage probability converges to $1-\alpha$, and its length is $O_{\Prob}(p^{-1/2})$, both uniformly over $\theta\in\Theta_p^+$.
For the second moment $m_2$, the estimator is $\widehat m_2$, with asymptotic variance $\tau_{x^2}^2=c_{22}$.
For the fourth moment $m_4$, the proposed estimator takes the explicit form $ \widehat m_4 =\frac1p\sum_{j=1}^p \left(\widetilde\beta_j^4 -6\widehat v\widetilde\beta_j^2 +3\widehat v^2\right). $
Its asymptotic variance follows by setting $\varphi(x)=x^4$ in \eqref{eq:cltvariance}.
In particular, it involves $m_6$ through $F_{(\varphi')^2}=16m_6$, which can also be estimated using the proposed estimator.

The previous results can also extend to joint inference naturally.
For a fixed collection of polynomial functionals $\mathbf F=(F_{\varphi_1},\ldots,F_{\varphi_q})^\top$, the asymptotic covariance matrix $\Gamma = (\Gamma_{ij})_{i,j}$ is determined by
\begin{equation}
\Gamma_{ij}
=\frac12\left\{
\tau_{\varphi_i+\varphi_j}^2
-\tau_{\varphi_i}^2-\tau_{\varphi_j}^2
\right\},
\qquad 1\le i,j\le q.
\label{eq:joint-functional-covariance}
\end{equation}
Each entry can be consistently estimated using the corresponding untruncated plug-in variance estimates.
The joint Gaussian approximation, together with the delta method, then provides feasible inference for smooth functions of $\mathbf F$, provided the resulting asymptotic variance is bounded away from zero.

\begin{remark}[Empirical coefficient variance]\label{rmk:variance}
Although the empirical coefficient variance
\[
g(m_1,m_2)=m_2-m_1^2
=\frac1p\sum_{j=1}^p(\beta_j-m_1)^2
\]
is not of the form \eqref{eq:functional} for a fixed $\varphi$, we can estimate it and construct confidence intervals using the joint Gaussian approximation for the first two moments and the delta method.
Specifically, it can be estimated by $\widehat m_2-\widehat m_1^2$, where $\widehat m_1=\widehat F_x=p^{-1}\sum_{j=1}^p\widetilde\beta_j$.
The asymptotic variance is
\begin{equation}
\tau_g^2=c_{22}-4m_1^2c_{12}+4m_1^2(v+dm_1^2).
\label{eq:coefficient-variance-asymptotic}
\end{equation}
Replace $m_1,v$ by $\widehat m_1,\widehat v$, and use $\widehat m_2,\widehat{\sigma^2}$ in the spectral formulas \eqref{eq:inference-spectral-terms} for $c_{12},c_{22}$.
Denote the resulting plug-in estimate by $\widetilde{\tau_g^2}$ and set $\widehat\tau_g^2=\max\{\widetilde{\tau_g^2},p^{-1}\}$, with positive square root $\widehat\tau_g$.
Under the model assumptions and \eqref{eq:positive-noise}, we have
\begin{equation}
\sup_{\theta\in\Theta_p^+}\sup_{z\in\mathbb R}
\left|
\Prob\left\{
\frac{\sqrt p\{(\widehat m_2-\widehat m_1^2)-(m_2-m_1^2)\}}
{\widehat\tau_g}\le z
\right\}-\Phi(z)
\right|\to 0,
\label{eq:coefficient-variance-clt}
\end{equation}
which further yields the confidence intervals.
\end{remark}

\section[The role of a random eigenbasis]{The role of random eigenbasis}
\label{sec:random-orientation}

Recall that we assume $\Sigma=U\Lambda U^\top$, where $\Lambda$ is a diagonal matrix.
We model the unknown covariance eigenbasis as random a priori with $U\sim\operatorname{Haar}(\mathbb O_p)$, while $\beta$ remains deterministic.
For each dataset, a single realization of $U$ is shared by all $n$ observations.
Conditional on $U$, the rows of $X$ are independent with distribution $N(0,U\Lambda U^\top/n)$.
Our estimation and inference results hold uniformly over $\Lambda$ and $\beta$, with the risks and probabilities averaged over $U$ as well as the observed data.
They do not require the same guarantees to hold for every fixed eigenbasis matrix $U$.

When $\Lambda=I_p$, the covariance is $I_p$ for every $U$, hence the model includes the standard isotropic Gaussian design.
When the eigenvalues differ, however, the signal variance $\beta^\top\Sigma\beta/n$ depends on the alignment between $\beta$ and the population eigendirections.
For instance, if the spectrum contains both $1/2$ and $1$, $\beta^\top\Sigma\beta/n$ may be $\|\beta\|_2^2/(2n)$ or $\|\beta\|_2^2/n$ when $\beta$ lies in the corresponding eigenspace.
Averaging over the Haar prior on $U$ gives
\[
\Expect_U(\beta^\top\Sigma\beta)
=\frac{\operatorname{tr}(\Lambda)}{p}
\|\beta\|_2^2.
\]
Moreover, the same rotational invariance ensures that the normalized ridge estimator in Section~\ref{subsec:ridge} is unbiased for $\beta$.

We next show that the randomness of $U$ plays an essential statistical role by studying the worst-case risk for the second moment and related functionals over a class of deterministic covariance matrices with unrestricted covariance eigenbases, where the parametric estimation rate is no longer attainable.

\begin{theorem}
\label{thm:x2-no-haar}
Consider the linear regression model with $n=p$,
\begin{equation}
Y=X\beta+\varepsilon,\quad\text{with}\quad
X_{i\cdot}^\top\overset{\mathrm{i.i.d.}}{\sim}
N(0,\Sigma/p),\quad
\varepsilon\sim N(0,I_p),
\label{eq:fixed-orientation-model}
\end{equation}
where $X$ and $\varepsilon$ are independent, and both $\Sigma$ and $\beta$ are deterministic unknown parameters.
For every fixed $B>0$,
\begin{equation}
\lim_{p\to\infty}
p\inf_T
\sup_{\substack{I_p/2\preceq\Sigma\preceq I_p\\
                 \|\beta\|_\infty\le B}}
\Expect_{\Sigma,\beta}
\left\{\biggl(T(X,Y)-\frac{\|\beta\|_2^2}{p}\biggr)^2\right\}
=\infty,
\label{eq:nohaar-main}
\end{equation}
where the infimum is over all measurable estimators based on $(X,Y)$.
The same conclusion holds for $F_\varphi(\beta)$ whenever $\varphi$ is continuous on $[-B,B]$ and twice continuously differentiable near some $b\in(-B,B)$ with $\varphi''(b)\ne0$.
\end{theorem}

Theorem~\ref{thm:x2-no-haar} rules out a uniform parametric rate $p^{-1}$ for $m_2$ over deterministic covariance matrices satisfying $I_p/2\preceq\Sigma\preceq I_p$, even when the noise variance is known.
In contrast, Theorem~\ref{thm:parametric-rates} shows that this rate is attainable when the risk is averaged over the random eigenbasis $U$.
This contrast demonstrates that the random eigenbasis is not merely a technical device for the theoretical analysis, but has substantive implications for statistical estimation.
The impossibility result concerns uniform estimation over the entire class of deterministic covariances; the parametric rate may still be attained for particular covariance matrices, such as $\Sigma=I_p$.

Notably, $m_2=\|\beta\|_2^2/p$ is itself invariant under orthogonal transformations.
Thus, the difficulty does not arise from the coordinatewise nature of general coefficient functionals, but from unrestricted alignment between the coefficient vector and the unknown population eigendirections.

The proof exploits the difficulty of recovering signals along directions associated with small sample eigenvalues.
Intuitively, by coordinating the choice of $\Sigma$ and $\beta$, we construct two models whose differences are concentrated in these poorly informed directions, making their observed data distributions difficult to distinguish.
Nevertheless, the contributions of these differences to $\|\beta\|_2^2/p$ accumulate, producing a separation that can be arbitrarily large relative to $p^{-1/2}$.
Consequently, no estimator can achieve uniformly bounded risk at the parametric order $p^{-1}$.
The rigorous construction and its extension to general functionals are given in Section~\ref{sec:without-haar} of the Supplementary Material.

\section{Simulation studies}
\label{sec:numerical-studies}

In this section, we investigate the accuracy of the proposed estimation and the coverage of the proposed confidence intervals.
Data are generated from the linear regression model
\[
Y=X\beta+\varepsilon,
\]
where $\varepsilon\sim N(0,0.5^2I_n)$ is independent of $X$.
Throughout the experiments, we fix the ridge parameter at $\lambda=1$ and use $1000$ independent replications for each setting.
We consider
\[
p\in\{512,1024,2048\},
\qquad
n/p\in\{1/4,1/2,1,2,4\}.
\]
To examine the effect of the covariance structure, we consider
\[
\begin{aligned}
\text{Spectrum I:}\quad
\Lambda=I_p,\qquad
\text{Spectrum II:}\quad
\Lambda=\operatorname{diag}
\left(\frac12 I_{p/2},\frac32 I_{p/2}\right).
\end{aligned}
\]
In each replication, we first draw a $U\sim\operatorname{Haar}(\mathbb O_p)$ and generate the rows of $X$ according to $X_{i\cdot}^\top\mid U \overset{\mathrm{i.i.d.}}{\sim} N\left(0, (1/n) U\Lambda U^\top\right),$ for $i=1,\ldots,n$.
Spectrum I corresponds to an isotropic Gaussian design with covariance $I_p/n$, whereas spectrum II introduces a more general anisotropic covariance structure.

To examine the performance of our method across different coefficient configurations, we consider four choices of $\beta$:
\[
\begin{alignedat}{2}
&\mathrm{A}:\quad
\beta=(\mathbf{1}_{p/2}^{\top},-\mathbf{1}_{p/2}^{\top})^{\top},
&&\qquad \mathrm{B}:\quad
\beta=\sqrt{3}p^{-1}(1-p,3-p,\ldots,p-1)^{\top},
\\[4pt]
&\mathrm{C}:\quad
\beta=(\mathbf{1}_{3p/4}^{\top},-\mathbf{1}_{p/4}^{\top})^{\top},
&&\qquad \mathrm{D}:\quad
\beta=(\mathbf{0}_{p/2}^{\top},\mathbf{1}_{p/4}^{\top},
-\mathbf{1}_{p/4}^{\top})^{\top}.
\end{alignedat}
\]
where $\mathbf{1}_k$ and $\mathbf{0}_k$ denote the $k$-dimensional vectors of ones and zeros, respectively.
Configuration A has equally many positive and negative coefficients of unit magnitude, whereas B has approximately uniformly distributed coefficients over $[-\sqrt{3},\sqrt{3}]$.
Configuration C introduces an imbalance between positive and negative coefficients, while D includes a substantial proportion of zero coefficients.
These settings allow us to assess the effects of coefficient heterogeneity, sign imbalance, and signal strength on functional estimation and inference.

Recalling that $F_\varphi = p^{-1}\sum_{j=1}^p \varphi(\beta_j)$ and specifically $m_r = p^{-1}\sum_{j=1}^p \beta_j^r$.
The experiments consider six estimation targets
\begin{equation}
\label{eq:simulation-targets}
m_4,\quad m_2-m_1^2,\quad
F_{\exp(x/5)},\quad F_{\cos(x/3)},\quad
F_{1/(5-x)},\quad F_{|x|}.
\end{equation}
The first one is a polynomial functional, while $m_2-m_1^2$ is a smooth composition of two moments.
The functions $\exp(x/5)$ and $\cos(x/3)$ are entire, with Taylor coefficients satisfying the summability conditions in Theorems~\ref{thm:parametric-rates} and~\ref{thm:functional-clt}.
The function $1/(5-x)$ is analytic on a neighbourhood of $[-2,2]$ with a pole at $x=5$; its best uniform approximation error satisfies the condition in Proposition~\ref{prop:analytic-rates}(i) with $\gamma=\operatorname{arcosh}(5/2)$.
The function $|x|$ is Lipschitz continuous but not differentiable at zero, and its best uniform approximation error has order $K^{-1}$, satisfying the condition in Theorem~\ref{thm:algebraic-rates} with $s=1$.
These targets allow us to examine estimation and inference across different kinds of regularity.

We compare the proposed estimators with two alternatives:
direct plug-in using the same normalized ridge estimator $\widetilde\beta$ and the empirical Bayes method of moments \citep[EBMoM;][]{fan2026empirical}.
All methods use the same simulated observations in each replication. For the proposed method, polynomial and composite targets are estimated without approximation, while the remaining targets use polynomial approximations with degrees chosen according to our theoretical results.
For EBMoM, we estimate the coefficient distribution using the spline reconstruction procedure of \citet[Appendix~C.1]{fan2026empirical} and estimate each target functional by evaluating it at the estimated distribution.
More implementation details, including the choice of tuning parameters, are given in Section~\ref{sec:additional-numerical} of the Supplementary Material.

The full experiment comprises 120 settings, covering all combinations of 3 dimensions, 5 values of $n/p$, 2 spectra, and 4 coefficient configurations.
We present the results for $p=1024$ and spectrum II in the main text and report the remaining results in Section~\ref{sec:additional-numerical} of the Supplementary Material.
Figure~\ref{fig:simulation-main-rmse} displays the root mean squared errors (RMSEs).
For the first five targets, the proposed estimators achieve lower RMSEs than their direct plug-in counterparts, in agreement with our theory.
For example, under the Gaussian approximation to the coordinates of $\widetilde\beta$, the plug-in estimator of $m_4$ incurs a bias of $6vm_2+3v^2$, which the Hermite correction removes.
Compared with EBMoM, the proposed method achieves comparable behavior for moment $m_4$ but substantially lower RMSEs for functionals with general $\varphi$ such as $F_{\exp(x/5)}$, $F_{\cos(x/3)}$, and $F_{1/(5-x)}$.

The average absolute coefficient $F_{|x|}$ exhibits a different pattern. Away from zero, its local linearity mitigates the bias of direct plug-in. The proposed estimator can incur additional bias from polynomial approximation, which EBMoM avoids by evaluating the functional directly under the fitted coefficient distribution.
This explains why the proposed estimator does not always outperform direct plug-in or EBMoM for configurations A--C.
Under configuration~D, however, half of the coefficients are zero, hence the plug-in bias becomes much more pronounced, whereas the proposed estimator avoids this bias and achieves substantially lower RMSE.
Taken together, these highlight the advantage of the proposed method for general targets, particularly nonpolynomial and even nonsmooth functionals.

\begin{figure}
\centering
\includegraphics[width=0.90\linewidth]{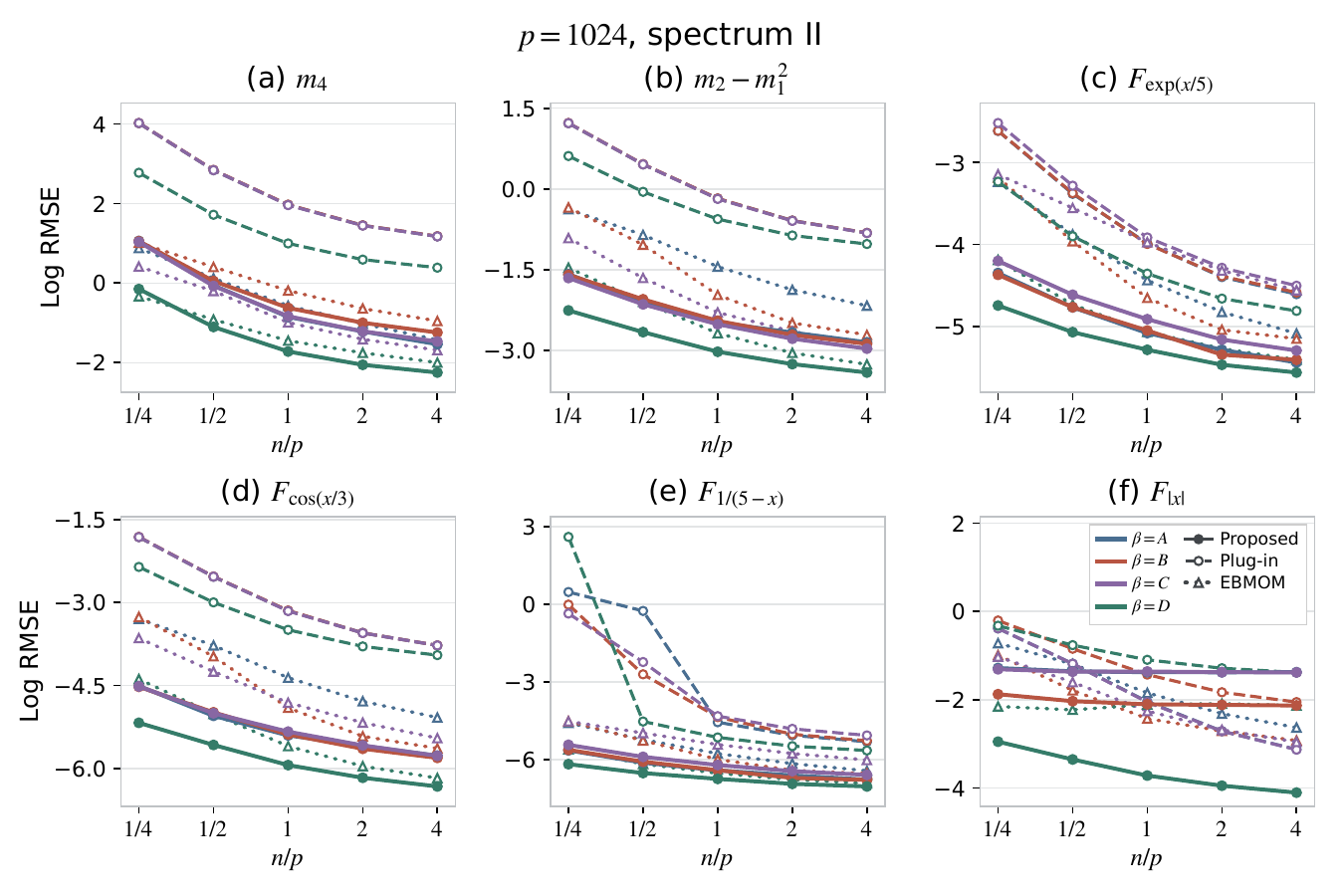}
\setlength{\figwidth}{0.9\linewidth}
\caption{Estimation error for $p=1024$ and spectrum II.
Panels (a)--(f) follow the target order in \eqref{eq:simulation-targets}.
The vertical axis is the logarithmic root mean squared error and the horizontal axis is $n/p$.
Colours distinguish coefficient configurations A--D.
Solid, dashed and dotted lines denote Proposed, Plug-in and EBMOM, respectively.
Each point is based on $1000$ replications.}
\label{fig:simulation-main-rmse}
\end{figure}

\begin{figure}
\centering
\includegraphics[width=0.69\linewidth]{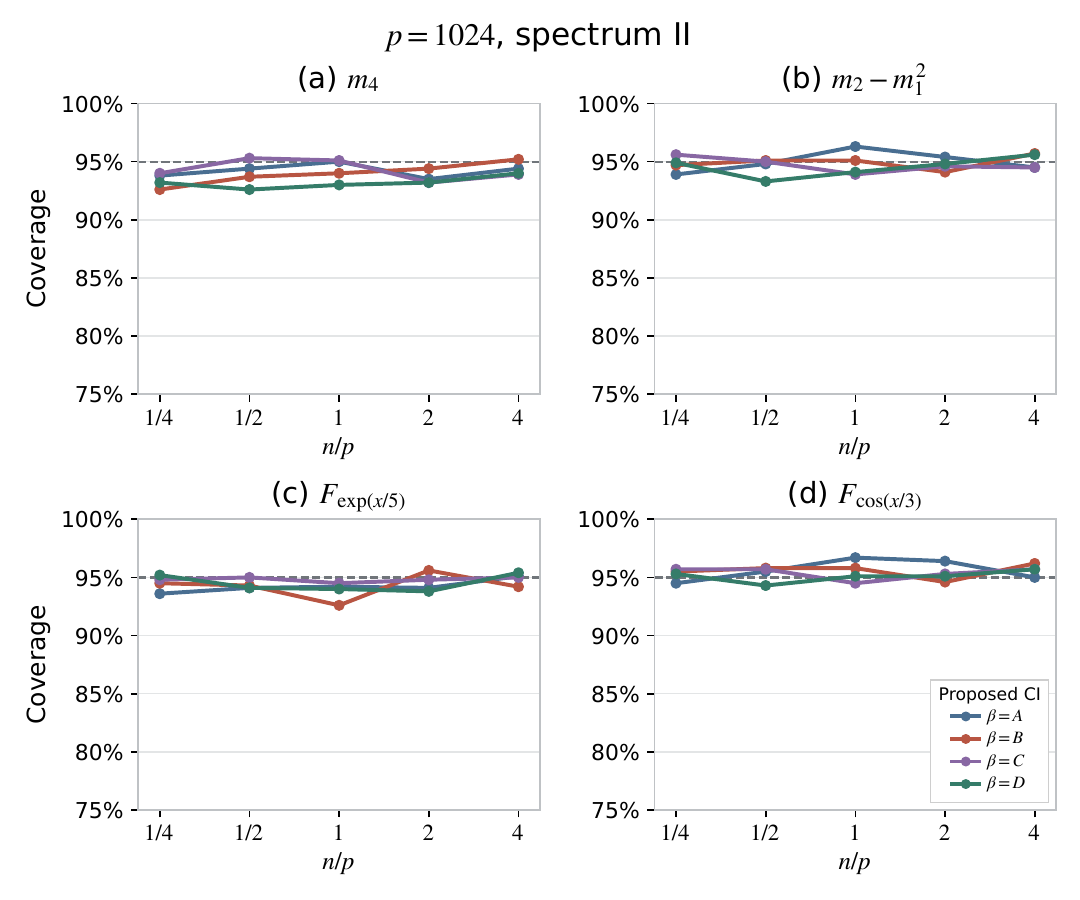}
\setlength{\figwidth}{0.9\linewidth}
\caption{Empirical coverage of nominal $95\%$ intervals for $p=1024$ and spectrum II.
Panels (a)--(d) correspond to the first four targets in \eqref{eq:simulation-targets}.
Colours distinguish coefficient configurations A--D; the horizontal dashed line marks $95\%$.
Each point is based on $1000$ replications.}
\label{fig:simulation-main-coverage}
\end{figure}

Figure~\ref{fig:simulation-main-coverage} reports the empirical coverage of nominal $95\%$ confidence intervals for the first four targets, which satisfy the condition in Theorem~\ref{thm:functional-clt} and its extension to composite functionals.
The intervals are constructed using the proposed variance estimators as in Section~\ref{sec:inference}, with both $v$ and $\sigma^2$ estimated from the data.
Across the displayed settings and targets, empirical coverage remains close to the $95\%$.
More results are given in Section~\ref{sec:additional-numerical} of the Supplementary Material, examining the effects of increasing dimension and spectral heterogeneity.

\section{Real Data Applications}
\label{sec:realdata}
This section applies the proposed method to two real datasets. The first estimates the frequency-dependent gain variance of a broadband power amplifier. Since the dataset contains far more observations than parameters, we can estimate an empirical reference as ``underlying true value'' from large samples and subsample the training data to examine estimation accuracy across different ratios $n/p$.
The second application studies wavefront coherence in the James Webb Space Telescope through a nonlinear functional, where the sample size $n$ and dimension $p$ are  of comparable order.

\subsection{Power amplifier gain variation}
Broadband power amplifiers are core components of millimeter-wave and fifth-generation (5G) wireless links, where wide bandwidths induce frequency-dependent amplitude and phase variations.
Wideband characterization isolates this frequency-dependent linear response from nonlinear distortion \citep{angelotti2020broadband,gibiino2022error}; the dispersion of the resulting gains across frequencies directly determines the error of a common-gain approximation and is the focus of this subsection.

We analyze 60\,GHz measurements of a QuinStar power amplifier from \citet{pospisil2021digitally}. The \href{https://github.com/romanmarsalekBUT/60GHz_PA_data/blob/main/sync_OFDM_320SC_QAM16_Pavgin_minus20_long.mat}{public dataset} pairs known transmitted waveforms with time-aligned outputs across 300 orthogonal frequency-division multiplexing frames, each spanning $|\mathcal K|=320$ active frequencies (subcarriers) and 1024 complex time samples after cyclic-prefix removal. Letting $U_{fk}$ denote the known Fourier input at frequency $k\in\mathcal K$ in frame $f$ and $Z_{ft}$ the corresponding complex output at time $t$, Fourier synthesis yields
\begin{equation}
Z_{ft}=\sum_{k\in\mathcal K}w_{ftk}H_k+\epsilon_{ft},
\qquad
w_{ftk}=\frac{U_{fk}}{1024}\exp(2\pi{\rm i}kt/1024),
\label{eq:pa-working-model}
\end{equation}
where $H_k=a_k+{\rm i}b_k$ is the effective complex gain at frequency $k$ and $\epsilon_{ft}$ absorbs measurement noise and nonlinear distortion. Separating real (in-phase) and imaginary (quadrature) parts casts \eqref{eq:pa-working-model} into $Y=X\beta+\epsilon$ with $\beta=(a^\top,b^\top)^\top\in\mathbb R^p$, $a=(a_k)_{k\in\mathcal K}$, $b=(b_k)_{k\in\mathcal K}$ and $p=2|\mathcal K|=640$. When the gains $H=(H_k)_{k\in\mathcal K}$ vary across frequencies, replacing them by a single shared gain $g\in\mathbb C$ incurs an approximation error driven by this heterogeneity, characterized by the empirical variance
\begin{equation}
V(H)
=\frac{1}{|\mathcal K|}\sum_{k\in\mathcal K}|H_k-\bar H|^2
=2m_2-\bar a^2-\bar b^2,
\label{eq:pa-gain-variance}
\end{equation}
where $\bar a$ and $\bar b$ are the averages of $a$ and $b$, $\bar H=\bar a+{\rm i}\bar b$, and $m_2=p^{-1}\|\beta\|_2^2$. Thus $V(H)$ is a smooth composition of $m_2$ and two block averages of $\beta$, extending Remark~\ref{rmk:variance}.

To evaluate estimation performance, we split the 300 frames into a training set and a held-out reference set, consisting of 180 and 120 frames, respectively.
After excluding the final two held-out frames due to an abrupt drop in the estimated gain magnitude, we use the remaining $1024 \times 118 = 120{,}832$ complex-valued observations to construct a benchmark for $V(H)$: we estimate the complex gains separately on two disjoint segments of the held-out set and take the real part of their centered cross-product, yielding $V_{\mathrm{ref}} = 0.01392$.
Because the training set contains far more observations than $p=640$, we evaluate the proposed method across three sample sizes with $n/p\in\{1/2,1,2\}$ ($n=320,640,1280$).
We exclude the first and last 32 time points of each prefix-removed frame from the sampling pool, leaving \(960\) points per frame.
For each \(n\), we uniformly sample \(n\) distinct frame--time pairs from the pool of \(960\times 180=172,800\) pairs and retain either the real or the imaginary part of each selected output with equal probability, so that each selected pair contributes one observation. We repeat this subsampling 100 times for each \(n\).
For each subsample, we center the design and response separately within the real- and imaginary-output rows and center the response around a common-gain baseline. Letting $X$ and $Y$ denote the resulting design matrix and response vector, we divide both by $s=\|X\|_{\rm F}/\sqrt p$ and apply \eqref{eq:normalized_ridge} with $\lambda=1$ to obtain $\widetilde\beta$. We then estimate $V(H)$ by $2\widehat m_2-\{\widehat{\bar a}\}^{2}-\{\widehat{\bar b}\}^{2}$, where $\widehat m_2$ is the proposed second-moment estimator and $\widehat{\bar a}$ and $\widehat{\bar b}$ are the block averages of $\widetilde\beta$ corresponding to $a$ and $b$.

\begin{table}[h]
\centering
\caption{Root mean squared errors from $V_{\rm ref}$ (in units of $10^{-2}$) across 100 subsamples for each sample size $n$ (with $p=640$).}
\label{tab:pa-estimation}
\begin{tabular}{@{}lccc@{}}
\hline
Estimator & $n=320$ & $n=640$ & $n=1280$\\
\hline
Proposed & 0.428 & 0.257 & 0.131\\
Plug-in & 6.505 & 3.062 & 1.347\\
EBMoM & 0.713 & 0.677 & 0.648\\
\hline
\end{tabular}
\end{table}

Similar to Section~\ref{sec:numerical-studies}, we compare our estimator with the plug-in alternative and EBMoM method.
As summarized in Table~\ref{tab:pa-estimation}, the proposed estimator is substantially closer to $V_{\mathrm{ref}}$, much reducing the mean square error from $V_{\mathrm{ref}}$.
Moreover, the proposed $95\%$ confidence intervals lie entirely above zero in 94, 100, and 100 of the 100 repeats at $n/p=1/2$, $1$, and $2$, respectively, indicating nonzero gain heterogeneity ($V(H)>0$) in this measurement record.
These results provide evidence against a frequency-independent gain model, supporting the use of frequency-dependent gain and phase compensation \citep{pospisil2021digitally}, even from proportional sample sizes.

\subsection{Space telescope wavefront coherence}
\label{subsec:jwst-wavefront}
The James Webb Space Telescope monitors the alignment of its 18 primary-mirror segments from defocused images of a calibration star \citep{rigby2023jwstperformance,ray2026nircamwavefronts}.
Following a mirror displacement in early 2024, segment C5 retained an axial offset of about $1.06\,\mu\mathrm{m}$ between two correction visits; to resolve potential phase wrapping, additional $1.87\,\mu\mathrm{m}$ measurements had been scheduled alongside the routine $2.12\,\mu\mathrm{m}$ wavelength for both visits \citep{perrin2024jwstmirror}.
We analyze publicly archived NIRCam exposures and Wavefront Sensing Subsystem (WSS) products from the \href{https://archive.stsci.edu/missions-and-data/jwst}{Mikulski Archive for Space Telescopes}, comparing four target exposures per wavelength acquired prior to the second correction (1 March 2024) against the pre-event reference wavefront (25 February 2024).
At each wavelength ($2.12\,\mu\mathrm{m}$ in filter F212N and $1.87\,\mu\mathrm{m}$ in filter F187N), we form two exposure groups, each consisting of a pair of weak-lens images with opposite signs of defocus (WLM8 and WLP8).
Each observation corresponds to a quality-screened detector pixel valid across the matched target and baseline images, while the $p=576$ columns partition each of the 18 mirror segments into 32 approximately equal-area pupil regions. The two groups yield $n=503$ and $478$ at $2.12\,\mu\mathrm{m}$ and $n=499$ and $514$ at $1.87\,\mu\mathrm{m}$, placing all four exposure groups in the regime of $n<p$.

At wavelength $\ell$, let $\theta^{(\ell)}=(\theta_1^{(\ell)},\dots,\theta_p^{(\ell)})^\top$ denote the regional phase differences of the target wavefront relative to the pre-event reference, with entries taken modulo $2\pi$ in $(-\pi,\pi]$ and centered across the $p$ regions since a global phase shift is unobservable. Because the mirror was restored to nominal alignment after the second correction and matched exposures are available at both wavelengths, we adopt this state as a common baseline and linearize the diffraction intensity around the baseline wavefront. Specifically, we register each baseline image to its matched target image, calibrate its flux and background, and normalize the resulting intensity difference by the standard deviation of the retained target pixels.
Let $X_0$ be the Jacobian matrix of the diffraction intensity with respect to the regional phases at the baseline wavefront under the same registration, flux calibration and normalization. Adding the first-order contribution of the known phase difference between the baseline and pre-event reference wavefronts to the normalized intensity difference yields the response $Y_0$ satisfying the working linear model $Y_0 = X_0\theta^{(\ell)} + \varepsilon_0$, where $\varepsilon_0$ absorbs measurement noise and linearization error.

To quantify wavefront coherence across the pupil, we target the relative cosine
\begin{equation}
C_{\rm rel}(\ell)=\frac{1}{p}\sum_{j=1}^p\cos\theta_j^{(\ell)},
\qquad \text{where}\quad
2\{1-C_{\rm rel}(\ell)\}=\frac{1}{p}\sum_{j=1}^p\left|e^{{\rm i}\theta_j^{(\ell)}}-1\right|^2.
\label{eq:jwst-relative-cosine}
\end{equation}
Under the equal-area and uniform-amplitude approximation, $C_{\rm rel}(\ell)$ equals the real part of the normalized pupil-field overlap: values near $1$ indicate close phase agreement with the reference wavefront, whereas values strictly below $1$ reflect phase distortion. Rescaling $(X_0,Y_0)$ by $s=\|X_0\|_{\rm F}/\sqrt p$ gives $(X,Y)=(X_0/s,Y_0/s)$ with $\beta=\theta^{(\ell)}$; we apply \eqref{eq:functional_estimator} and \eqref{eq:functional-confidence-interval} with $\varphi(x)=\cos x$, $\lambda=1$, and Taylor degrees $6$ and $2$ for point and variance estimation, respectively.

\begin{table}[h]
\centering
\caption{Estimates and nominal $95\%$ confidence intervals for the wavefront phase coherence functional (with $p=576$).}
\label{tab:jwst-relative-cosine}
\begin{tabular}{@{}lcrcc@{}}
\hline
Wavelength & Group & $n$ & Estimate & Confidence interval \\
\hline
$2.12\,\mu\mathrm{m}$ & 1 & 503 & 0.997701 & \([0.99419,1.00122]\) \\
 & 2 & 478 & 0.997384 & \([0.99383,1.00094]\) \\
$1.87\,\mu\mathrm{m}$ & 1 & 499 & 0.991183 & \([0.98766,0.99471]\) \\
 & 2 & 514 & 0.988782 & \([0.98528,0.99228]\) \\
\hline
\end{tabular}
\end{table}

Table~\ref{tab:jwst-relative-cosine} summarizes the estimates and $95\%$ confidence intervals, which show a  contrast between the two wavelengths.
At $2.12\,\mu\mathrm{m}$, both intervals cover $1$, showing no significant evidence of departure from the reference wavefront.
At $1.87\,\mu\mathrm{m}$, by contrast, both intervals lie strictly below $1$, indicating reduced wavefront coherence.
This contrast reflects the underlying wave optics: upon reflection, the $1.06\,\mu\mathrm{m}$ axial offset of segment C5 doubles to an optical path change of roughly $2.12\,\mu\mathrm{m}$.
Because this equals nearly one full wavelength at $2.12\,\mu\mathrm{m}$, it leaves the target and reference wavefronts nearly indistinguishable in phase at that wavelength.
At $1.87\,\mu\mathrm{m}$, however, the same optical path change induces a nonzero residual phase mismatch between segment C5 and the remaining segments, exposing the misalignment and explaining why the $1.87\,\mu\mathrm{m}$ measurements were needed to guide the second correction.
Overall, the proposed procedure captures this wavelength-dependent phase ambiguity even under $n<p$, demonstrating the potential of our framework for scientific inference on nonlinear functionals in complex high-dimensional inverse problems.